\documentclass[11pt]{amsart}
\usepackage[T1]{fontenc}
\usepackage{amsmath,amssymb,amsthm,mathtools}
\usepackage[margin=1.15in]{geometry}
\usepackage{tikz}
\usetikzlibrary{arrows.meta}
\definecolor{branch}{RGB}{0,93,100}
\definecolor{charge}{RGB}{143,60,18}
\tikzset{
  graph/.style={font=\small, line cap=round, line join=round},
  point/.style={draw=black!75,rounded corners=2pt,inner xsep=4pt,
    inner ysep=2.1pt,fill=white,minimum height=15pt},
  chosen/.style={point,draw=branch,fill=branch!7,very thick,text=branch},
  earlier/.style={point,fill=black!16},
  omitted/.style={point,dashed,draw=black!65},
  ordinary/.style={draw=black!65,thin},
  route/.style={draw=branch,line width=1.25pt},
  skipped/.style={draw=black!60,densely dashed},
  onedge/.style={fill=white,inner sep=1.2pt,font=\footnotesize},
  level/.style={font=\footnotesize,anchor=east,text=black!75},
  horizontal/.style={draw=charge,semithick,-{Stealth[length=4pt]}}
}
\usepackage{enumitem}
\usepackage[colorlinks=true,linkcolor=black,citecolor=black,urlcolor=black]{hyperref}

\theoremstyle{plain}
\newtheorem{theorem}{Theorem}[section]
\newtheorem{lemma}[theorem]{Lemma}

\theoremstyle{definition}

\newtheorem{example}[theorem]{Example}
\newcommand{\one}{\mathbf{1}}
\newcommand{\Z}{\mathbb Z}
\title[Sharp growth exponents for graphs]{Sharp Growth Exponents for Graphs with Nonnegative Lin--Lu--Yau Curvature}
\author{Suyu Zhao}
\address{Tsinghua University, Beijing, China}
\email{zhao-sy24@mails.tsinghua.edu.cn}
\date{}
\hypersetup{
  pdftitle={Sharp Growth Exponents for Graphs with Nonnegative Lin--Lu--Yau Curvature},
  pdfauthor={Suyu Zhao}
}

\begin{document}
\raggedbottom

\begin{abstract}
Let $G$ be a connected simple unweighted graph with nonnegative Lin--Lu--Yau curvature and maximum degree at most $d\ge2$. Set $k=\lfloor d/2\rfloor$. We prove that every sphere of integer radius $t\ge0$ has $O_d((1+t)^{k-1})$ vertices and every ball of radius $R\ge1$ has $O_d(R^k)$ vertices, uniformly in the center. The ball bound extends the sharp exponent of Bai, Cheng, and Hua for bipartite graphs to general graphs under these hypotheses. The $d$-regular bipartite examples $\Z^k$ for even $d$ and $\Z^k\square K_2$ for odd $d$ attain both exponents. The proof partitions the vertices into $O_d(1)$ ordered geodesic trees and counts each edge within a distance sphere once, at its later endpoint in the induced order.
\end{abstract}
\maketitle

\section{Introduction}
Ollivier introduced a transport-based Ricci curvature for Markov chains \cite{Ollivier} and asked for a discrete analogue of Bishop--Gromov comparison \cite[Problem~L]{OllivierSurvey}. Lin, Lu, and Yau introduced the limiting graph curvature used here \cite{LLY}. Early work of Paeng \cite{Paeng} and Benson, Ralli, and Tetali \cite{BRT} gave exponential volume bounds under curvature assumptions. The work of Benson, Ralli, and Tetali also motivated the question of whether nonnegative curvature forces a polynomial ball bound whose constants depend only on the maximum degree.

Progress on this question came through both random-walk estimates and geometric comparison. Salez \cite{Salez} ruled out bounded-degree expander families with nonnegative Ollivier--Ricci curvature. Building in part on an isoperimetric inequality of M\"unch \cite{MunchIso}, Brena, Hutchcroft, and M\"unch \cite{BHM} proved polynomial growth for vertex-transitive graphs and obtained an averaged quasi-polynomial volume estimate for finite bounded-degree graphs. Zhou \cite{Zhou} obtained a uniform subexponential bound at every center, including on infinite bounded-degree graphs. In a complementary direction, the Laplacian characterization of M\"unch and Wojciechowski \cite[Theorem~2.1]{MW} allows curvature to be used through comparison along edges. We use its one-sided comparison for Lipschitz functions in Section~\ref{sec:rank}.

For nonnegative Lin--Lu--Yau curvature, Bai, Cheng, and Hua \cite[Theorem~1.2]{BCH} proved a uniform polynomial ball bound with exponent $\lfloor 3d/2\rfloor-2$ and obtained the optimal exponent $\lfloor d/2\rfloor$ for bipartite graphs. Ding, Liu, and Zhou \cite[Theorem~A.1]{DLZ} gave a different proof based on distances to sets and obtained the exponent $d-2$ in the simple-graph case for $d\ge3$. These results lead to the sharp-exponent question addressed here. A related line concerns relative volume comparison. For example, Bai and Cheng \cite{BCDoubling} proved volume doubling for infinite bounded-degree graphs with nonnegative curvature and finitely many triangles. The estimates below concern absolute sphere and ball sizes.

Let $G=(V,E)$ be a connected, locally finite, simple unweighted graph. Write $D_x$ for the degree of $x$, $d_G$ for graph distance, and $B(o,R)$ and $S(o,t)$ for the closed ball and sphere about $o$. Throughout the paper, curvature refers to Lin--Lu--Yau curvature for the normalized simple random walk. We extend the sharp ball exponent $\lfloor d/2\rfloor$ to general graphs and prove the sharp bound of order $(1+t)^{\lfloor d/2\rfloor-1}$ for individual spheres.

\begin{theorem}\label{thm:main}
Let $d\ge 2$ be an integer, and set $k=\lfloor d/2\rfloor$. Let $G=(V,E)$ be a connected simple unweighted graph of maximum degree at most $d$, finite or infinite, with nonnegative Lin--Lu--Yau curvature for simple random walk. There is a constant $C_d$ depending only on $d$ such that, for every $o\in V$, every integer $t\ge0$ and every real $R\ge1$,
\[
 |S(o,t)|\le C_d(1+t)^{k-1},\qquad |B(o,R)|\le C_d R^k.
\]
Both exponents are optimal, even among $d$-regular bipartite graphs.
\end{theorem}

The starting point of our proof is the ordered-geodesic-tree method of Bai, Cheng, and Hua \cite[\S3]{BCH}. Their construction uses lexicographically first geodesics, lowers the distance function on earlier branches, and controls the sum of child ranks by Laplacian comparison. Their local Laplacian formula already counts earlier neighbors at the same distance \cite[Lemma~3.4]{BCH}. In their proof of the sharp bipartite bound, the absence of such edges allows a doubled perturbation, and a distance median supplies a root for the count \cite[\S\S4--5]{BCH}. This suggests asking how the same-sphere term can be used when these edges are present. We keep the distance layers about the original center and organize the count as follows.
\begin{enumerate}[label=(\roman*)]\itemsep3pt
\item \textbf{Adapting the rank estimate (\S\ref{sec:rank}).} We apply the ordered-tree construction to the upward paths from a new root in a set closed under parents. The local estimate retains the parent counts from the full graph and includes same-sphere neighbors in previously removed pieces.
\item \textbf{Partition into rooted pieces (\S\ref{sec:roots}).} We successively choose a root with at most as many remaining children as original parents. A preliminary growth estimate confines all these roots to a ball about $o$ whose radius depends only on $d$. This supplies a partition into a number of pieces bounded in terms of $d$, with a nonpositive starting Laplacian on each piece.
\item \textbf{Summation over an entire sphere (\S\ref{sec:spheres}).} The order of piece removal and the path order within each piece give a single order on each sphere. In the summed rank inequality, each same-sphere edge contributes once at its later endpoint, including edges joining different pieces. Combining this sum with the count of paths of rank sum less than $k$ gives a contracting recurrence for the sphere size plus half the number of incoming edges.
\end{enumerate}
Appendix~\ref{app:ball} gives a direct proof with an explicit bound for ball sizes.

\section{Ordered geodesic trees}\label{sec:rank}
\subsection{The lowered distance function}
For an edge $xy$, let $\mu_x^\varepsilon$ be the probability measure assigning mass $1-\varepsilon$ to $x$ and $\varepsilon/D_x$ to each neighbor. With $W_1$ denoting the minimum transport cost for $d_G$, the curvature is
\[
 \kappa_{\mathrm{LLY}}(x,y)=\lim_{\varepsilon\downarrow0}
 \frac{1-W_1(\mu_x^\varepsilon,\mu_y^\varepsilon)}{\varepsilon}.
\]
The one-vertex graph satisfies Theorem~\ref{thm:main} directly. We henceforth assume that $G$ has at least two vertices and write $Lh(x)=D_x^{-1}\sum_{z\sim x}(h(z)-h(x))$ for the normalized graph Laplacian. We use nonnegative curvature in the following form.
\begin{equation}\label{eq:curv}
 x\sim y,\quad h(y)-h(x)=1,\quad h\text{ is 1-Lipschitz}
 \quad\Longrightarrow\quad Lh(x)\ge Lh(y).
\end{equation}
Indeed, for the one-step measures of idleness $1-\varepsilon$, the difference of the expectations of $h$ is $1+\varepsilon(Lh(y)-Lh(x))$. This is at most their transport distance. Subtract from one, divide by $\varepsilon$ and let $\varepsilon\downarrow0$ in the curvature definition~\cite{LLY}.

Fix $o$ throughout and put $f(x)=d_G(o,x)$. Call neighbors one level below $x$ its \emph{parents}, those one level above its \emph{children}, and edges within a level \emph{horizontal}. Orient edges between consecutive levels upwards. Let $a_x$ be the number of all parents of $x$, and $m_F(x)$ the number of its children in $F\subseteq V$. These levels and parent counts will remain fixed even when we start a tree at another vertex.

Say that $F$ is closed under parents if it contains every parent of each of its vertices. For such an $F$ the function $h_F=f-\one_{V\setminus F}$ is 1-Lipschitz. Its increment along an upward edge is zero or one, and its horizontal differences have absolute value at most one. At $x\in F$,
\begin{equation}\label{eq:basic}
 D_x Lh_F(x)=m_F(x)-a_x-\#\{z\sim x:f(z)=f(x),\ z\notin F\}.
\end{equation}

\begin{figure}[ht]
\centering
\begin{tikzpicture}[graph,x=1cm,y=1.04cm]
\node[chosen] (x) at (0,0) {$x=(0,2)$};
\node[omitted] (u) at (-2,1) {$(1,2)$};
\node[point] (v) at (2,1) {$(5,2)$};
\node[omitted] (l) at (-3.25,0) {$(0,1)$};
\node[point] (r) at (3.25,0) {$(0,3)$};
\node[point] (o) at (0,-1) {$(0,0)$};
\foreach \dest/\value in {u/0,v/+1,l/-1,r/0}
  \draw[ordinary] (x)--node[onedge,pos=.54] {$\value$} (\dest);
\draw[ordinary] (x)--node[right=2pt,font=\footnotesize] {$-1$} (o);
\foreach \row/\num in {1/2,0/1,-1/0}
  \node[level] at (-4,\row) {$f=\num$};
\end{tikzpicture}
\caption{The five edges at $x$. Delete the two dashed vertices and all their upward descendants to obtain $F$. Each edge label is $h_F(z)-h_F(x)$. The deleted child contributes $0$, while the deleted horizontal neighbor contributes $-1$. Thus $5Lh_F(x)=1-1-1=-1$.}
\label{fig:lower}
\end{figure}
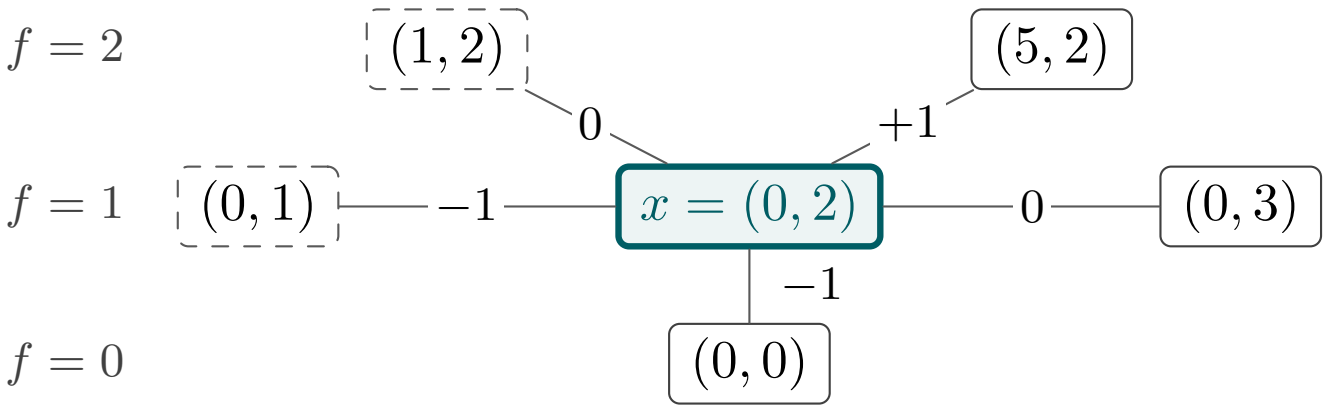

Throughout the figures, we use the Cartesian product $C_6\square K_4$ of a six-cycle and the complete graph on four vertices. The center is $o=(0,0)$, with cycle coordinates taken modulo six and clique coordinates $0,1,2,3$. This graph has degree five and nonnegative curvature by the same translation coupling used in the sharpness examples in Section~\ref{sec:spheres}. Figure~\ref{fig:lower} illustrates the two effects of lowering a neighbor.

\subsection{The rank inequality}
Let $F$ be closed under parents and fix $v\in F$. Let $Q$ consist of $v$ and all vertices reachable from $v$ by upward paths in $F$. Call $Q$ a \emph{piece}. Every child in $F$ of a vertex in $Q$ belongs to $Q$. Thus $F\setminus Q$ is closed under parents. In the tree construction below, parent counts still refer to the full graph. In particular, a vertex in $Q$ can have a parent in $F\setminus Q$.

Choose a total order on the vertices. The \emph{first path} to $x\in Q$ is the lexicographically first upward path from $v$ to $x$ in $F$. There are only finitely many candidates. The first paths form a tree because every prefix is itself a first path. Every upward step increases $f$ by one, so the tree path from $v$ to $x$ has length $f(x)-f(v)$ and is a geodesic in $G$. Let $c_x$ count the children of $x$ in this tree. On a tree edge $x\to y$, the \emph{rank} $j(x,y)$ is the number of tree children of $x$ preceding $y$. Write $q_x$ for the \emph{rank sum} on the tree path from $v$ to $x$.

For $x\in Q$ let $b_x$ count its horizontal neighbors that are either outside $F$ or in $Q$ with an earlier first path. Put
\[
 \sigma(x)=\frac{c_x-a_x-b_x}{D_x}.
\]
The following adapts the ordered-tree estimates of Bai, Cheng, and Hua~\cite[Lemmas~3.1--3.2, Proposition~3.3, and Lemma~3.4]{BCH} to a single piece. Their same-sphere term counts neighbors lowered by the path order. Here $b_x$ also counts neighbors lowered by a previous removal.

\begin{lemma}\label{lem:rank}
For every $x\in Q$ we have
\begin{equation}\label{eq:rank}
 -1\le \sigma(x)\le Lh_F(v)-q_x/d .
\end{equation}
At relative depth $n$ in $Q$ there are at most $\binom{n+p}{p}$ vertices with $q_x\le p$ for any integer $p\ge0$.
\end{lemma}

\begin{proof}
Let $E_x$ consist of the vertices of $Q$ whose first paths precede the first path to $x$ at a first differing vertex. Paths related by prefix are excluded. The set $E_x$ is closed under children in $F$. Appending a step to an earlier path gives a path still earlier at the first difference, and the least path to its endpoint is earlier as well. Thus $F_x=F\setminus E_x$ is closed under parents.

The children of $x$ in $F_x$ are precisely its tree children. If the extension by a child is beaten by another path to that child, the other path must depart earlier from the prefix to $x$. Conversely, an extension in the tree has the path to $x$ as prefix and so is retained. Since $E_x$ removes exactly the earlier horizontal neighbors within $Q$, the count in~\eqref{eq:basic} gives $Lh_{F_x}(x)=\sigma(x)$. In particular $\sigma(v)=Lh_F(v)$.

Let $x\to y$ be a tree edge. The path to $x$ is a prefix of the path to $y$, so every path that precedes the path to $x$ at a first difference also precedes the path to $y$. Hence $E_x\subseteq E_y$ and $F_y\subseteq F_x$. The paths to the $j(x,y)$ earlier tree children of $x$ first differ from the path to $y$ at the last step. These children therefore belong to $E_y\setminus E_x$.

Both $x$ and $y$ belong to $F_y$, so $h_{F_y}(y)-h_{F_y}(x)=1$. Since $F_y$ is closed under parents, \eqref{eq:curv} applies to $h_{F_y}$. To compare the two Laplacians at $x$, note that its own value stays equal to $f(x)$ while the value at each neighbor in $E_y\setminus E_x$ drops by one. All other neighboring values stay fixed. In particular,
\[
 Lh_{F_y}(x)-Lh_{F_x}(x)
 =-\frac{\#\{z\sim x:z\in E_y\setminus E_x\}}{D_x}
 \le -\frac{j(x,y)}{D_x}.
\]
Combining the two comparisons gives
\[
 \sigma(y)=Lh_{F_y}(y)\le Lh_{F_y}(x)
 \le \sigma(x)-\frac{j(x,y)}{D_x}.
\]
Sum down the path and use $D_x\le d$. The lower bound follows from the Lipschitz property. Finally, the rank sequence specifies the path from $v$ uniquely. Counting length-$n$ sequences of nonnegative integers of sum at most $p$ gives the stated binomial bound.
\end{proof}

\begin{figure}[ht]
\centering
\begin{tikzpicture}[graph,x=1cm,y=1.02cm]
\node[chosen] (o) at (0,0) {$o$};
\node[earlier] (a) at (-3,1) {$(0,1)$};
\node[chosen] (b) at (0,1) {$x=(1,0)$};
\node[point] (c) at (3,1) {$(0,2)$};
\node[earlier] (ab) at (-3,2) {$(1,1)$};
\node[earlier] (bb) at (0,2) {$(2,0)$};
\node[chosen] (bc) at (3,2) {$y=(1,2)$};
\node[earlier] (abb) at (-1.5,3) {$(2,1)$};
\node[earlier] (bbc) at (1.5,3) {$(2,2)$};
\draw[skipped] (b)--(ab) (c)--(bc) (bb)--(abb) (bc)--(bbc);
\draw[semithick] (abb)--(ab)--(a)--node[onedge,sloped,above] {$j=0$}(o)--(c) (b)--node[onedge,right=1pt] {$j=0$}(bb)--(bbc);
\draw[route] (o)--node[onedge,right=1pt,text=branch] {$j=1$}(b)
  --node[onedge,sloped,above,text=branch] {$j=1$}(bc);
\foreach \row in {0,1,2,3} \node[level] at (-3.93,\row) {$f=\row$};
\end{tikzpicture}
\caption{Upward edges among the nine vertices shown. Solid edges give the first paths and dashed edges show the unused alternatives. The bold path has $q_y=2$. Shaded gray vertices belong to $E_y$, including $(2,2)$, whose first path uses $(2,0)$ and bypasses $y$.}
\label{fig:paths}
\end{figure}
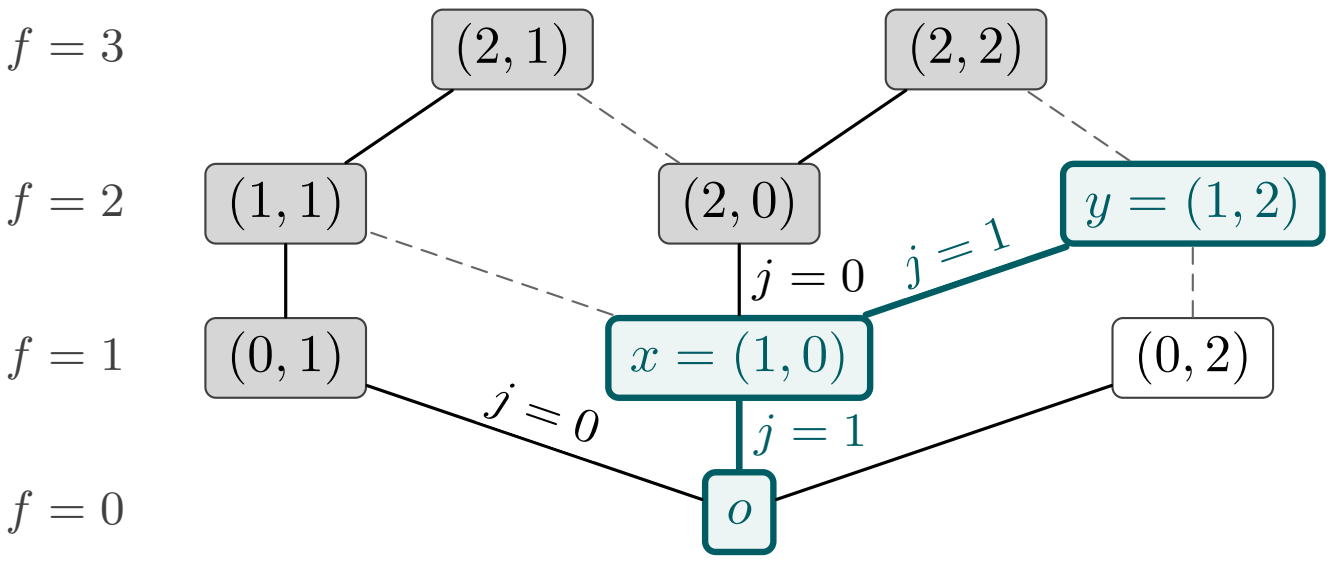

\begin{example}\label{ex:paths}
Take $F=V$ and $v=o$. Order the first three children of $o$ as $(0,1),(1,0),(0,2)$, and put $(2,0)$ before $(1,2)$ before $(1,3)$ at level two. Although $(1,1)$ is a child of $x=(1,0)$ in the graph, it is reached first through $(0,1)$. Thus the first two tree children of $x$ are $(2,0)$ and $y=(1,2)$. Figure~\ref{fig:paths} shows why the rank sequence of $y$ is $(1,1)$.
\end{example}

\section{A bounded number of starting vertices}\label{sec:roots}
Apply Lemma~\ref{lem:rank} first with $F=V$ and $v=o$. Since $Lf(o)=1$, every rank sum in this tree is at most $2d$. Hence for all integers $t,r\ge0$,
\begin{equation}\label{eq:rough}
 |S(o,t)|\le\binom{t+2d}{2d},\qquad |B(o,r)|\le\binom{r+2d+1}{2d+1}.
\end{equation}
Fix an integer $r_d\ge1$ so large that $(1+1/d)^{r_d}>M_d:=\binom{r_d+2d+1}{2d+1}$. This is possible by exponential growth on the left and polynomial growth on the right.

\begin{lemma}\label{lem:pieces}
The graph admits a partition into at most $M_d$ pieces as in \S\ref{sec:rank}. Each starting vertex $v$ satisfies $f(v)<r_d$ and $Lh_F(v)\le0$ for the set $F$ present just before its piece is removed.
\end{lemma}

\begin{proof}
Every nonempty set $F$ closed under parents contains $o$. We claim there is a $v\in F$ with $f(v)<r_d$ and $m_F(v)\le a_v$. Suppose instead that $m_F(x)>a_x$ at every vertex of $F$ below level $r_d$. For $0\le i<r_d$, put $T_i=F\cap B(o,i)$ and $A_i=F\cap S(o,i)$. Let $E(A_i,A_{i+1})$ denote the set of edges between the two indicated sets. Then
\[
 \sum_{x\in T_i}\bigl(m_F(x)-a_x\bigr)=|E(A_i,A_{i+1})|.
\]
Each upward edge internal to $T_i$ contributes once with each sign. Every parent of a vertex in $T_i$ also lies in $T_i$, so the only surviving terms come from edges leaving $T_i$ for $A_{i+1}$. The summands are positive integers, and each vertex of $A_{i+1}$ has at most $d$ parents. Thus
\[
 d|A_{i+1}|\ge |E(A_i,A_{i+1})|\ge |T_i|,
 \qquad
 |T_{i+1}|\ge (1+1/d)|T_i|.
\]
As $|T_0|=1$, this gives $|T_{r_d}|\ge (1+1/d)^{r_d}>M_d$, contradicting~\eqref{eq:rough}.

Start with $F=V$. Choose such a $v$, take its piece $Q$, and replace $F$ by $F\setminus Q$. Equation~\eqref{eq:basic} gives the required sign before removal. The remaining set is closed under parents. Each step removes a new vertex from the same fixed ball $B(o,r_d)$, so this process ends in at most $M_d$ steps, even for an infinite graph.
\end{proof}

Order each sphere first by the order of removal of the pieces, then by first paths within each piece. The number $b_x$ in Section~\ref{sec:rank} now counts exactly the horizontal neighbors preceding $x$ in this order. Indeed, the vertices outside the then-current $F$ are precisely those in earlier pieces. Every vertex in $F\setminus Q$ belongs to a later piece. Lemmas~\ref{lem:rank} and~\ref{lem:pieces} give the estimate used in Section~\ref{sec:spheres} and Appendix~\ref{app:ball}.
\begin{equation}\label{eq:main}
             c_x+\frac{q_xD_x}{d}\le a_x+b_x \qquad(x\in V).
\end{equation}

\begin{figure}[ht]
\centering
\begin{tikzpicture}[graph,x=1cm,y=1cm]
\foreach \idx/\leftpos/\rightpos in {2/2.15/5.45,3/6.9/8.3}{
  \node[point] (l\idx) at (\leftpos,0) {$(2,\idx)$};
  \node[point] (r\idx) at (\rightpos,0) {$(4,\idx)$};
}
\node[earlier,thick] (root) at (-.7,0) {$(2,1)$};
\node[point] (r1) at (.7,0) {$(4,1)$};
\node[chosen] (mid) at (3.8,0) {$(3,0)$};
\node[earlier,thick] (a) at (0,1.55) {$(3,1)$};
\node[chosen] (b) at (3.8,1.55) {$(3,2)$};
\node[chosen] (c) at (7.6,1.55) {$(3,3)$};
\draw[ordinary] (a)--(r1) (l2)--(b)--(r2) (l3)--(c)--(r3);
\draw[ordinary,preaction={draw=white,line width=2.8pt}] (a)--(mid);
\draw[very thick] (root)--(a);
\draw[route,preaction={draw=white,line width=3.3pt}] (b)--(mid)--(c);
\draw[horizontal] (a)--(b);
\draw[horizontal] (b)--(c);
\draw[horizontal] (a.north east) to[out=35,in=145] (c.north west);
\foreach \id/\val in {a/0,b/1,c/2}
  \node[font=\footnotesize,text=charge,above=2pt] at (\id.north) {$b=\val$};
\node[level] at (-1.5,1.55) {$S_4$};
\node[level] at (-1.5,0) {$S_3$};
\end{tikzpicture}
\caption{All edges incident to $S_4$, with $S_i=S(o,i)$. The bold tree edges belong to $Q_1$, rooted at $(2,1)$ and shown in gray, and $Q_2$, rooted at $(3,0)$ and shown in teal. Thin edges show the other parents. Each horizontal arrow points to the endpoint that counts the edge.}
\label{fig:piece}
\end{figure}
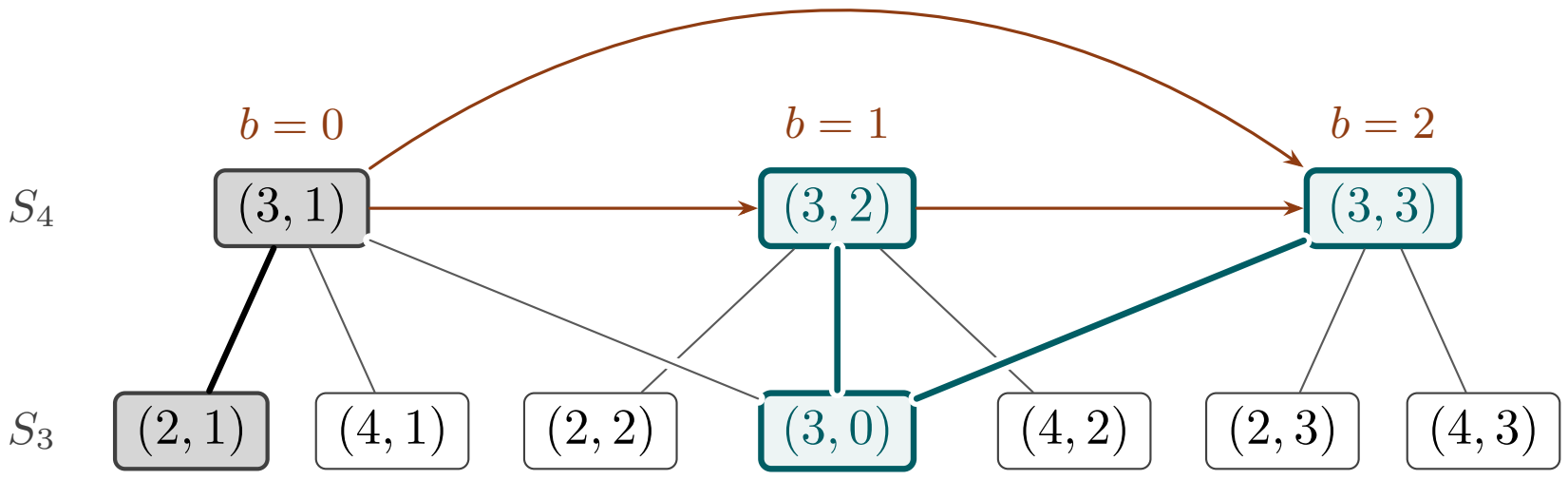

\begin{example}\label{ex:piece}
Return to $C_6\square K_4$. First choose $(2,1)$, which has two parents and one child. Its piece $Q_1$ consists of $(2,1)$ and $(3,1)$. Before this deletion $(3,0)$ had three children and two parents. It now has only two children, so it can start $Q_2$. Choose $(3,2)$ before $(3,3)$ in this second tree.

The last sphere is a triangle. As Figure~\ref{fig:piece} shows, the two edges from $Q_1$ to $Q_2$ each contribute once to the sum of the $b_x$, as does the edge inside $Q_2$. Thus the three values of $b_x$ are $0,1,2$ and $0+1+2$ counts all three edges.
\end{example}

\section{Counting on spheres}\label{sec:spheres}
\begin{proof}[Proof of Theorem~\ref{thm:main}]
Put $n_t=|S(o,t)|$. Write $e_t$ for the number of edges from level $t$ to $t+1$ and $\ell_t$ for the number of horizontal edges at level $t$. Let $V_t=\sum_{x\in S(o,t)}D_x$ be the sum of the graph degrees of the vertices in the sphere, and let $u_t$ count those with $q_x<k$. Since each tree meets this sphere at a single relative depth at most $t$, Lemmas~\ref{lem:rank} and~\ref{lem:pieces} give
\begin{equation}\label{eq:few}
 u_t\le M_d\binom{t+k-1}{k-1}=O_d((1+t)^{k-1}).
\end{equation}
For the remaining vertices, the rank term in~\eqref{eq:main} is at least $(k/d)D_x$. The next step is to sum the inequality over the sphere so that the parent and horizontal-neighbor counts can be expressed in terms of edge totals.

All piece roots lie below level $r_d$. Thus, for $t\ge r_d$, every vertex at level $t+1$ has exactly one tree parent at level $t$. Each horizontal edge at level $t$ is counted once, at the later of its endpoints, even across different pieces. Therefore
\[
 \sum_{f(x)=t} c_x=n_{t+1},\qquad
 \sum_{f(x)=t}a_x=e_{t-1},\qquad
 \sum_{f(x)=t}b_x=\ell_t .
\]
As $V_t=e_{t-1}+e_t+2\ell_t$, summation of~\eqref{eq:main} yields
\begin{align*}
 n_{t+1}+\frac{k}{d}V_t-ku_t
 &\le n_{t+1}+\frac1d\sum_{f(x)=t}q_xD_x\\
 &\le e_{t-1}+\ell_t
  =\frac12 V_t+\frac12(e_{t-1}-e_t).
\end{align*}
Each vertex with $q_x<k$ contributes at most $k$ to the deficit from $(k/d)V_t$, since $D_x\le d$. To absorb the difference $(e_{t-1}-e_t)/2$ between consecutive edge counts, set $Z_t=n_t+e_{t-1}/2$. Moving $-e_t/2$ to the left gives
\[
 Z_{t+1}\le Z_t-n_t+\left(\frac12-\frac{k}{d}\right)V_t+ku_t .
\]
For $d=2k$, the coefficient of $V_t$ is zero. For $d=2k+1$, it is $1/(2d)$, so the term is at most $n_t/2$ by $V_t\le dn_t$. In both cases,
\[
 Z_{t+1}\le Z_t-\frac{n_t}{2}+ku_t .
\]
Every edge counted by $e_{t-1}$ has an endpoint on level $t$, so $e_{t-1}\le V_t\le dn_t$. Thus $Z_t\le (1+d/2)n_t$, which gives
\begin{equation}\label{eq:contract}
              Z_{t+1}\le\left(1-\frac1{d+2}\right)Z_t+ku_t .
\end{equation}
By~\eqref{eq:rough}, the initial value satisfies
\[
 Z_{r_d}\le (1+d/2)n_{r_d}
          \le (1+d/2)\binom{r_d+2d}{2d}.
\]
On iterating~\eqref{eq:contract} up to level $t$, each $u_s$ with $r_d\le s<t$ is bounded by $M_d\binom{t+k-1}{k-1}$ by~\eqref{eq:few}. The geometric weights sum to at most $d+2$. Therefore
\[
 Z_t\le Z_{r_d}+k(d+2)M_d\binom{t+k-1}{k-1}
 \qquad(t\ge r_d).
\] This proves the sphere estimate, with~\eqref{eq:rough} for smaller levels. Sum up to $\lfloor R\rfloor$ to obtain the ball estimate.

\par\medskip
\noindent\textbf{Sharpness.} Use the nearest-neighbor lattice $\Z^k$ when $d=2k$ and its Cartesian product $\Z^k\square K_2$ when $d=2k+1$. These are $d$-regular. They are bipartite by the parity of the sum of the lattice coordinates, including the $K_2$ coordinate in the product.

These graphs are Cayley graphs of the abelian groups $\Z^k$ and $\Z^k\times(\Z/2\Z)$, respectively. For adjacent $x,y$, translation by $y-x$ sends $\mu_x^\varepsilon$ to $\mu_y^\varepsilon$. The displacement $y-x$ is a generator, so each vertex is transported to a neighbor. This gives $W_1(\mu_x^\varepsilon,\mu_y^\varepsilon)\le1$ and hence $\kappa_{\mathrm{LLY}}(x,y)\ge0$.

Take the origin as center and fix the $K_2$ coordinate at the center's value in the product. A lattice point in this slice with nonnegative coordinates $(n_1,\ldots,n_k)$ has distance $n_1+\cdots+n_k$ from the center. There are $\binom{t+k-1}{k-1}$ such points on the sphere of radius $t$, and summing over levels gives $\binom{t+k}{k}$ in the ball of integer radius $t$. These lower bounds have the powers claimed in Theorem~\ref{thm:main}.
\end{proof}

\appendix
\section{A direct proof of the volume bound}\label{app:ball}
One can obtain the ball estimate directly from~\eqref{eq:main}. Put $T=B(o,r)$ for an integer $r\ge1$, let $U$ count the vertices in $T$ with $q_x<k$, and write $V(T)=\sum_{x\in T}D_x$. Lemmas~\ref{lem:rank} and~\ref{lem:pieces} give
\[
 U\le M_d\sum_{n=0}^r\binom{n+k-1}{k-1}=M_d\binom{r+k}{k}.
\]
The sum $\sum_{x\in T}c_x$ counts tree edges whose initial vertex lies in $T$, including any tree edges that leave the ball. Each vertex of $T$ other than a piece root has one tree parent in $T$. Consequently,
\[
 \sum_{x\in T}c_x
 \ge |T|-\#\{\text{piece roots in }T\}\ge |T|-M_d.
\]
Each internal upward edge is counted at its upper endpoint by $a_x$, and each horizontal edge is counted at its later endpoint by $b_x$. All parents and horizontal neighbors of vertices in $T$ lie in $T$, so $\sum_{x\in T}(a_x+b_x)=|E(G[T])|$. As in the sphere estimate, vertices with $q_x<k$ contribute at most $kU$ to the deficit from $(k/d)V(T)$. Summing~\eqref{eq:main} gives
\[
 |T|-M_d+\frac{k}{d}V(T)-kU
 \le |E(G[T])|\le\frac12 V(T).
\]
For both parities of $d$ we have $(1/2-k/d)V(T)\le |T|/2$. Hence
\[
 |B(o,r)|\le 2M_d\left(1+k\binom{r+k}{k}\right).
\]
Rounding down the radius gives the asserted estimate for real $R\ge1$.

\par\medskip
\noindent\textbf{Statement of AI Use.}
ChatGPT (OpenAI) was used to provide editorial feedback and assist with language editing and \LaTeX{} formatting. The author takes responsibility for the mathematical content and the final manuscript.


\begin{thebibliography}{10}
\bibitem{BCDoubling} S.~Bai and H.~Cheng, \emph{Graphs with nonnegative Ollivier--Ricci curvature and finitely many triangles are volume doubling}, preprint, \href{https://arxiv.org/abs/2612.20944}{arXiv:2612.20944}, 2026.
\bibitem{BRT} B.~Benson, P.~Ralli, and P.~Tetali, \emph{Volume growth, curvature, and Buser-type inequalities in graphs}, Int. Math. Res. Not. IMRN \textbf{2021} (2021), no.~22, 17091--17139, \href{https://doi.org/10.1093/imrn/rnz305}{doi:10.1093/imrn/rnz305}.
\bibitem{BCH} S.~Bai, H.~Cheng, and B.~Hua, \emph{Bounded-degree graphs with nonnegative Ollivier--Ricci curvature have polynomial volume growth}, preprint, \href{https://arxiv.org/abs/2612.08697}{arXiv:2612.08697}, 2026.
\bibitem{BHM} C.~Brena, T.~Hutchcroft, and F.~M\"unch, \emph{Transitive graphs of non-negative Ollivier--Ricci curvature have polynomial growth}, preprint, \href{https://arxiv.org/abs/2512.03968v2}{arXiv:2512.03968v2}, 2026.
\bibitem{DLZ} Y.~Ding, S.~Liu, and C.~Zhou, \emph{A short proof of polynomial growth under nonnegative Ollivier--Ricci curvature}, preprint, \href{https://arxiv.org/abs/2612.15157}{arXiv:2612.15157}, 2026.
\bibitem{LLY} Y.~Lin, L.~Lu, and S.-T.~Yau, \emph{Ricci curvature of graphs}, Tohoku Math. J. (2) \textbf{63} (2011), 605--627, \href{https://doi.org/10.2748/tmj/1325886283}{doi:10.2748/tmj/1325886283}.
\bibitem{MunchIso} {\raggedright F.~M\"unch, \emph{Ollivier curvature, isoperimetry, concentration, and log-Sobolev inequality}, preprint, \href{https://arxiv.org/abs/2309.06493}{arXiv:2309.06493}, 2023.\par}
\bibitem{MW} F.~M\"unch and R.~K.~Wojciechowski, \emph{Ollivier Ricci curvature for general graph Laplacians: Heat equation, Laplacian comparison, non-explosion and diameter bounds}, Adv. Math. \textbf{356} (2019), 106759, \href{https://doi.org/10.1016/j.aim.2019.106759}{doi:10.1016/j.aim.2019.106759}.
\bibitem{Ollivier} Y.~Ollivier, \emph{Ricci curvature of Markov chains on metric spaces}, J. Funct. Anal. \textbf{256} (2009), 810--864, \href{https://doi.org/10.1016/j.jfa.2008.11.001}{doi:10.1016/j.jfa.2008.11.001}.
\bibitem{OllivierSurvey} Y.~Ollivier, \emph{A survey of Ricci curvature for metric spaces and Markov chains}, in \emph{Probabilistic Approach to Geometry}, Adv. Stud. Pure Math. \textbf{57}, Math. Soc. Japan, 2010, 343--381.
\bibitem{Paeng} S.-H.~Paeng, \emph{Volume and diameter of a graph and Ollivier's Ricci curvature}, European J. Combin. \textbf{33} (2012), 1808--1819, \href{https://doi.org/10.1016/j.ejc.2012.03.029}{doi:10.1016/j.ejc.2012.03.029}.
\bibitem{Salez} J.~Salez, \href{https://doi.org/10.1007/s00039-022-00618-3}{\emph{Sparse expanders have negative curvature}}, Geom. Funct. Anal. \textbf{32} (2022), 1486--1513.
\bibitem{Zhou} C.~Zhou, \emph{Pointwise subexponential growth and near-diffusive displacement on bounded-degree graphs with non-negative Ollivier--Ricci curvature}, preprint, \href{https://arxiv.org/abs/2607.27162}{arXiv:2607.27162}, 2026.
\end{thebibliography}
\end{document}